\documentclass[11pt,a4paper]{article}
\IfFileExists{cmap.sty}{\usepackage{cmap}}{}
\usepackage[T1]{fontenc}
\usepackage{lmodern}
\usepackage[utf8]{inputenc}
\usepackage[english]{babel}
\usepackage{amsmath,amssymb,amsthm,booktabs,graphicx,xcolor}
\usepackage[left=23mm,right=23mm,top=22mm,bottom=22mm]{geometry}
\usepackage[unicode,hidelinks]{hyperref}
\hypersetup{pdftitle={The Anchor-Ternary Gap for the Odd Collatz Map: Weighted Geometric Progressions, Extremal Words, and Return Counts},pdfauthor={E. Dyachenko},pdfsubject={Number theory},pdfkeywords={Collatz map, valuation words, geometric progressions, return counts}}
\numberwithin{equation}{section}
\newtheorem{theorem}{Theorem}[section]

\newtheorem{lemma}[theorem]{Lemma}
\newtheorem{proposition}[theorem]{Proposition}
\newcommand{\dd}{\nu_2}
\newcommand{\Pset}{\mathcal P}

\title{\textbf{The Anchor--Ternary Gap for the Odd Collatz Map}\\[6pt]
\large Weighted Geometric Progressions, Extremal Words, and Return Counts}
\author{E. Dyachenko}
\date{December 17, 2026}
\begin{document}
\maketitle
\begin{abstract}
For the odd Collatz map, let $n_0=N$ be a positive odd integer and write
$3n_i+1=2^{m_i}n_{i+1}$ with $n_{i+1}$ odd. Set $\lambda_0=1$,
$\lambda_{i+1}=2^{m_i}\lambda_i/3$ and $C_i=\sum_{j<i}\lambda_j/3$.
We interpret $\lambda_i$ as the sum of the current terms of weighted
geometric progressions of ratio $2/3$, and $C_i$ as their cumulative
decrease. For $N>1$, let $R(N)$ count crossings from $C>\lambda$
to $C<\lambda$ strictly before the first visit to $1$.
Without assuming termination, we prove $R(N)<\log_{\rho_*}(N/2)$,
where $\rho_*=(2^{19}/3^{10})^{1/4}$, and show that the maximum of
$R(N)$ over odd $3\le N\le X$ has order $\log X$. The base $\rho_*$
is optimal for the growth of the sum $C_i+\lambda_i$ of the initial
terms at return levels. Finite repetitions of the valuation word
$(1,1,1,4,1,3,1,3,1,3)$ attain this rate in the limit. The limit
superior of $R(N)/\log_2 N$ remains unknown.

We also count starting values $1<N\le X$ whose exponents through the
first visit to $1$ consist of a nonempty run of ones followed by a
single even exponent. These ones correspond to rows of weight zero.
After subtracting $\frac14\log_2 X$ from this count and dividing by
$\log_3\log_2 X$, we obtain a limit superior of $1/2$ and a limit
inferior of $-1/2$.
\end{abstract}
{\raggedright
\noindent\textit{Mathematics Subject Classification 2020.} Primary 11B83, secondary 11A07, 11A63.\\
\textit{Keywords.} Collatz map, weighted geometric progressions, valuation words,
return counts, no-skipping rule, asymptotic enumeration.\par}

\section{The anchor and the table of progressions}
We call a fixed positive odd integer $N$ the \emph{anchor}. We translate
the interval $[0,N]$ to the right while keeping its length fixed.
The current odd integer $n_i$ at level $i$ is the \emph{core}. Set
\begin{equation}\label{eq:map}
 n_0=N,\qquad m_i=\dd(3n_i+1),\qquad g_i=2^{m_i},\qquad
 n_{i+1}=(3n_i+1)/g_i .
\end{equation}
Here $\dd(x)$ denotes the exponent of $2$ in $x$. We call $g_i$ the
\emph{actual divisor} since it equals $\gcd(3n_i+1,2^L)$ for any
$2^L\ge3n_i+1$. The successive exponents $m_i$ form the \emph{valuation word}.
We call the first visit to $1$ \emph{closure} and denote its level by
$\tau_1(N)$, with $\tau_1(N)=\infty$ if no such visit occurs.
Thus $\tau_1(1)=0$. The general Collatz problem~\cite{Lagarias} remains
open. Unless otherwise stated, we assume $N\ge3$.

\paragraph{Two counting problems.}
For a single anchor, how often does the sum of the current terms
return from below the accumulated translation to above it?
Among all anchors up to a given bound, how many close when the first
new row of positive weight appears after a nonempty run of zero weights?
The first question depends on the order in which positive weights
appear. The second depends on the length of the initial run.
Theorems~\ref{th:extreme} and~\ref{th:count-sharp} give our main results.

\subsection{Weights and shells}
At level $i$ the integer coordinate $z$ represents the point $z/3^i$.
Write
\[
 a_0=0,\quad a_i=\sum_{j<i}m_j,\quad \gamma=2/3,\quad
 \lambda_i=\frac{2^{a_i}}{3^i},\quad B_i=2^{a_i-i}.
\]
The initial row has weight $W_0=B_0=1$. At each subsequent level we
add a row of weight
\[
 W_{i+1}=B_{i+1}-B_i=B_i(2^{m_i-1}-1).
\]
Its first term is $W_{i+1}\gamma^{i+1}$. In general, the current term
of row $j$ at level $i\ge j$ is $W_j\gamma^i$, which we call the
\emph{row end}. All weights are nonnegative integers. The new row has
weight zero if $m_i=1$. When $m_i\ge2$ we say that a row is \emph{born}.
The table records every level, including those with zero weight, and
retains all earlier weights.

The row ends sum to $\sum_{j=0}^iW_j\gamma^i=B_i\gamma^i=\lambda_i$.
In the step $i\to i+1$ each existing term decreases by one third of
its value. The sum of these decreases is the \emph{shell} $s_i$.
Let $S_i$ denote the sum of the remaining terms of the old rows. Then
\[
 s_i=\sum_{j=0}^iW_j(\gamma^i-\gamma^{i+1})=\lambda_i/3,\qquad
 S_i=\sum_{j=0}^iW_j\gamma^{i+1}=2\lambda_i/3.
\]
Starting with $I_0=[0,N]$, we translate both endpoints by $s_i$ at
step $i$. Write $I_i=[C_i,X_i]$. Telescoping along each row gives
\begin{equation}\label{eq:physical}
 C_i=\sum_{\ell<i}s_\ell=\sum_{j=0}^{i-1}W_j(\gamma^j-\gamma^i),\qquad
 X_i=N+C_i,\qquad E_i=X_i-\lambda_i.
\end{equation}
Thus $E_i$ is the gap between the sum of the current terms and the right
endpoint. The entire first term of row $i$ enters $\lambda_i$, while
its contribution to $C_i$ is still zero.

\subsection{The same interval at successive levels}
In level units put $H_i=3^iC_i$ and $Z_i=3^iX_i$.
Changing the unit of length and then adding the shell gives
\begin{equation}\label{eq:intervalmove}
 I_i=\frac{[H_i,Z_i]}{3^i}\ \longmapsto\
 I_{i+1}=\frac{[3H_i+2^{a_i},\,3Z_i+2^{a_i}]}{3^{i+1}} .
\end{equation}
Since $X_0=N$ and $\lambda_i(n_i+1/3)=\lambda_{i+1}n_{i+1}$,
induction gives $X_i=\lambda_i n_i$. Equivalently,
\begin{equation}\label{eq:historysum}
 H_0=0,\qquad H_{i+1}=3H_i+2^{a_i},\qquad
 Z_i=3^iN+H_i=2^{a_i}n_i .
\end{equation}
This is the classical affine identity for a finite word, see~\cite{BS}.
In Tao's notation~\cite[(1.3)--(1.7)]{Tao}, $C_i/\lambda_i$ equals
$F_i(m_0,\ldots,m_{i-1})$. In earlier work on covers~\cite{DyachenkoCovers},
the author used this identity to study the transfer of binary blocks.
Here we count returns using the sum of the \emph{initial} terms of all rows.

\section{The mediant, the actual divisor, and the gap}
A \emph{stable node} at level $i$ is a point $2^e/3^i$ with integer
$e\ge0$. The scale $\lambda_i$ is always stable. Since $n_i$ is odd,
\eqref{eq:historysum} shows that the right endpoint $X_i$ is stable
exactly when $n_i=1$.

After translation, compare the new right endpoint with the sum of the
old row ends. Put $p_i=(n_i-1)/2$. Then
\begin{equation}\label{eq:mu}
 \mu_i=\frac{X_{i+1}}{S_i}=\frac{3n_i+1}{2}=3p_i+2,\qquad
 r_i=\dd(\mu_i),\qquad d_i=2^{r_i}=g_i/2 .
\end{equation}
The \emph{mediant} here is the operation $(a/b,c/d)\mapsto(a+c)/(b+d)$
applied to $3n_i/1$ and $1/1$. With unit denominators this is the
arithmetic mean. We impose no Farey adjacency condition. The branch
$3p_i+2$ occurs in Everett's map~\cite{Everett}, and coding finite
orbits by residue classes goes back to Terras~\cite{Terras}.
We call $d_i$ the \emph{2-part} of $\mu_i$.

The amount $D_i$ needed to close the gap and the actual first term
$h_{i+1}$ of the new row satisfy
\begin{equation}\label{eq:switch}
 D_i=X_{i+1}-S_i=E_i+S_i,\qquad W_{i+1}=B_i(d_i-1),\qquad
 h_{i+1}=W_{i+1}\gamma^{i+1}=(d_i-1)S_i .
\end{equation}
Let $T_i=\lambda_i-C_i$ be the coordinate of the scale after translating
the left endpoint back to zero. Since $X_{i+1}=\mu_iS_i$ and
$\lambda_{i+1}=d_iS_i$, we have
\begin{align}
 N-T_i&=E_i=\lambda_i(n_i-1),\label{eq:target}\\
 E_{i+1}&=D_i-h_{i+1}=S_i(\mu_i-d_i)\ge0,\label{eq:noskip}\\
 T_{i+1}-T_i&=(d_i-2)S_i=E_i-E_{i+1}.\label{eq:motion}
\end{align}
Inequality~\eqref{eq:noskip} expresses the \emph{no-skipping rule}.
Indeed, $\mu_i/d_i=n_{i+1}$ is a positive odd integer.
For $n_i>1$ the step closes the interval exactly when $\mu_i=d_i$.
Then $h_{i+1}=D_i$. Equation~\eqref{eq:motion} agrees with
\cite[Theorem~4, (28)]{DyachenkoCovers} under $O_i=T_i$, $\sigma_i=s_i$.
The gap increases for $g_i=2$, stays constant for $g_i=4$, and
decreases for $g_i\ge8$.

At closure, $2^{m_i}=3n_i+1\equiv1\pmod3$, so $m_i=2k$.
Thus the immediate predecessors of $1$ and their $p$-coordinates are
\begin{equation}\label{eq:candidates}
 y_k=\frac{4^k-1}{3},\qquad P_k=\frac{y_k-1}{2}=\frac{4^k-4}{6},
 \qquad\Pset=\{P_k:k\ge1\}.
\end{equation}
A first visit from $N>1$ requires $k\ge2$.
See also OEIS sequences \href{https://oeis.org/A002450}{A002450}
and \href{https://oeis.org/A020988}{A020988}.

\paragraph{Distinguishing a return from closure.}
For the anchor $7$ the cores are $7,11,17,13,5,1$. The table shows both
endpoints in units of $3^{-i}$ and the weight at each level.
\begin{center}\small
\begin{tabular}{@{}rrrrrrrrr@{}}
\toprule
$i$&$n_i$&$g_{i-1}$&$W_i$&$B_i$&$H_i$&$Z_i$&$3^iT_i$&$3^i E_i$\\\midrule
0&7&---&1&1&0&7&1&6\\
1&11&2&0&1&1&22&1&20\\
2&17&2&0&1&5&68&$-1$&64\\
3&13&4&1&2&19&208&$-3$&192\\
4&5&8&6&8&73&640&55&512\\
5&1&16&56&64&347&2048&1701&0\\\bottomrule
\end{tabular}
\end{center}
At level $4$ the weight $6$ changes the sign of $T_i$ from negative
to positive. The weight $56$ closes the entire gap at level $5$.

\section{Visits and returns}\label{sec:return}
Put $\theta_i=C_i/\lambda_i=H_i/2^{a_i}$. One shell and the actual
divisor give
\begin{equation}\label{eq:return-ratio}
 \theta_{i+1}=\frac{3\theta_i+1}{2^{m_i}},\qquad
 \lambda_{i+1}=d_i\gamma\lambda_i,\qquad W_{i+1}=B_i(d_i-1).
\end{equation}

Equality $\theta_i=1$ is impossible. Indeed, $\theta_0=0$ and, for
$i\ge1$, the numerator $H_i$ is odd by~\eqref{eq:historysum} while
the denominator $2^{a_i}$ is even.

A \emph{visit} is a level $1\le i<\tau_1(N)$ with $\theta_i<1$.
A \emph{departure} occurs when $\theta_{i-1}<1<\theta_i$, and a
\emph{return} when $\theta_{i-1}>1>\theta_i$. Since $T_i=N>0$ at
closure, the final step can itself be a return. We count only
nonterminal returns by setting
\begin{equation}\label{eq:Rdef}
 R(N)=\#\{1\le i<\tau_1(N):\ \theta_{i-1}>1>\theta_i\}.
\end{equation}
The anchor $7$ has two visits (levels $1$ and $4$) and one
nonterminal return (level $4$).

\begin{theorem}[Number of visits]\label{th:return-count}
The number of levels $i\ge1$ on the actual orbit with $n_i>1$
and $C_i\le\lambda_i$ is at most
\[
 1+\left\lfloor\log_{4/3}(3N/4)\right\rfloor .
\]
For odd $N\ge3$ this bound can be improved to
$2+\lfloor\log_{4/3}(9N/20)\rfloor$.
The anchor reaches $1$ if and only if every departure from
$C\le\lambda$ to $C>\lambda$ is followed by a return in finite time.
\end{theorem}
\begin{proof}
At every such level $n_i\ge5$, since an odd output is coprime to $3$.
Thus $5C_i\le5\lambda_i\le n_i\lambda_i=N+C_i$, giving $C_i\le N/4$.
The next shell is $\lambda_i/3$, so $C_{i+1}\ge(4/3)C_i$.
At all other steps $C$ also increases. If $i$ is the $r$th such level,
then $\tfrac13(4/3)^{r-1}\le C_i\le N/4$ because $C_1=1/3$.

If there is any visit, the first occurs at level $1$, since
$C_1=1/3<\lambda_1$. For $r\ge2$ we can start with
$C_2\ge1/3+2/9=5/9$, giving $(5/9)(4/3)^{r-2}\le N/4$.
For $r\le1$ the second bound holds since $9N/20>1$.

Initially $T_0=1$, and at closure $T=N>0$. Hence each earlier departure
is followed by a return no later than closure. Conversely, if the orbit
never reaches $1$, the bound just proved leaves only finitely many levels
with $T_i\ge0$, including level zero. The step after the last such level
is a departure with no subsequent return.
\end{proof}

\subsection{Growth of the sum of initial terms at a return}
Let $\mathcal M_i$ be the sum of the initial terms of all rows through level $i$.
\begin{equation}\label{eq:mass-first}
 \mathcal M_i=\sum_{j=0}^i W_j\gamma^j=C_i+\lambda_i,\qquad \mathcal M_0=1 .
\end{equation}
The second expression follows by adding the decreases in~\eqref{eq:physical}
to the remaining row ends. In particular, $\mathcal M_i$ includes the
entire first term of the new row. For $i\ge1$ we have
\begin{equation}\label{eq:mass-gain}
 \mathcal M_i-\mathcal M_{i-1}=h_i=W_i\gamma^i
   =\left(1-2^{1-m_{i-1}}\right)\lambda_i\ge0 .
\end{equation}
Indeed, $B_i/B_{i-1}=2^{m_{i-1}-1}$. Each old row makes a constant
contribution to $\mathcal M_i$ even as its current term decreases.

\begin{theorem}[One-step bound and order of the maximum]\label{th:crossings}
For every odd integer $N\ge3$ and every real $X\ge3$,
\begin{equation}\label{eq:crossbounds}
 R(N)<\log_{8/5}(N/2),\qquad
 \max_{\substack{3\le N\le X\\N\text{ odd}}}R(N)
 >\log_{16}X-4 .
\end{equation}
In particular, the maximum has order $\log X$ as $X\to\infty$.
\end{theorem}
\begin{proof}
At a return $T_i>T_{i-1}$, so $m_{i-1}\ge3$ by~\eqref{eq:motion}.
Since $C_i<\lambda_i$, equation~\eqref{eq:mass-gain} gives
$h_i\ge3\lambda_i/4>3\mathcal M_i/8$.
Hence $\mathcal M_i>(8/5)\mathcal M_{i-1}$.
Between returns the sum is nondecreasing. At every visit we also have
$5\lambda_i\le N+C_i<N+\lambda_i$, whence
\begin{equation}\label{eq:half}
 \mathcal M_i<2\lambda_i<N/2 .
\end{equation}
Starting from $\mathcal M_0=1$ gives the first bound, which also holds
for $R(N)=0$ since $N/2>1$.

For the lower bound, take any integer $j\ge3$ and set
\begin{equation}\label{eq:rep13}
 N^{(j)}=\frac{c_j16^j+5}{7},\qquad
 c_j=\begin{cases}
 2,&j\equiv0\pmod3,\\
 8,&j\equiv1\pmod3,\\
 4,&j\equiv2\pmod3 .
 \end{cases}
\end{equation}
This is an odd integer since $c_j16^j\equiv2\pmod7$.
We claim that the first $2j$ exponents form the word $(1,3)^j$.
If $x>0$ and $32\mid 7x-5$, then $x=32b+19$ with $b\ge0$.
The first two steps are
\[
 32b+19\xrightarrow{\,1\,}48b+29
       \xrightarrow{\,3\,}18b+11=y .
\]
Both quotients are odd, so the actual divisors are $2$ and $8$.
The input and output of the pair satisfy
\[
 y=(9x+5)/16,\qquad 7y-5=9(7x-5)/16.
\]
Starting from $7N^{(j)}-5=c_j16^j$, induction gives
$7n_{2r}-5=c_j9^r16^{j-r}$ for $0\le r\le j$.
For $r<j$ this is divisible by $32$, allowing the next pair of steps.
All cores on this prefix exceed $1$.

The translations by $\lambda_i/3$ and the scale changes in each pair give
\[
 \theta_{2r+1}=(3\theta_{2r}+1)/2,\qquad
 \theta_{2r+2}=(9\theta_{2r}+5)/16 .
\]
The second map fixes $5/7$. Subtracting this fixed point and using
$\theta_0=0$ gives
\[
 \theta_{2r}=\frac57\left(1-(9/16)^r\right).
\]
For $2\le r\le j$ these values lie between $1/3$ and $1$, since
$\theta_4=125/256$ and the expression increases with $r$ towards $5/7$.
Thus $\theta_{2r}<1<\theta_{2r+1}$ and $\theta_{2r+2}<1$ for each
$2\le r<j$, giving $R(N^{(j)})\ge j-2$.

For $X\ge4682$ take $j=\lfloor\log_{16}((7X-5)/8)\rfloor$.
Then $(7X-5)/8\ge16^3$, so $j\ge3$. Since $c_j\le8$, we have
$N^{(j)}\le X$, and $(7X-5)/8>X/16$ gives
\[
 R(N^{(j)})\ge j-2>\log_{16}((7X-5)/8)-3>\log_{16}X-4 .
\]
For $3\le X<4682$ the right-hand side is negative since $4682<16^4$.
The maximum already includes $R(3)=0$.
\end{proof}
For $j=3$ we obtain $1171$. The first three pairs yield $659,371,209$
in succession. Levels $2$ and $4$ are visits without a return.
At level $5$ we have $\theta_5=631/512>1$, followed by
$\theta_6=2405/4096<1$ at level $6$, the first return.

\subsection{When does a new row produce a return?}
Let $i_0$ be a departure level, so $\theta_{i_0-1}<1<\theta_{i_0}$.
By~\eqref{eq:return-ratio}, $m_{i_0-1}=1$ and $1<\theta_{i_0}<2$.
In particular, $i_0$ is nonterminal. We compute the 2-adic depth of
the core at this level from the anchor and the shells already added,
\begin{equation}\label{eq:return-depth}
 \delta_{i_0}=\dd(n_{i_0}-1)=\dd(3^{i_0}N+H_{i_0}-2^{a_{i_0}})-a_{i_0} .
\end{equation}
Reading the numerator of the gap in binary from the least significant
bit up to its first $1$ determines $\delta_{i_0}$ without specifying
any future exponents.

\begin{proposition}\label{prop:return-parity}
If $\delta_{i_0}=2L+2$, the first subsequent return occurs at level $i_0+L+1$.
If $\delta_{i_0}=2L+1$, there is no return through level $s=i_0+L+1$,
and $2<\theta_s<7/2$.
\end{proposition}
\begin{proof}
As long as $\dd(n-1)\ge3$, we have $m=2$, $n'-1=3(n-1)/4$,
and $\theta'-1=(3/4)(\theta-1)$. The depth decreases by two and the
ratio stays between $1$ and $2$. There are exactly $L$ such steps.
At residual depth $2$, $n\equiv5\pmod8$, so $m\ge3$ and $\theta'<7/8$.
At depth $1$, $n\equiv3\pmod4$, so $m=1$ and $2<(3\theta+1)/2<7/2$.
Both cases use the actual divisors.
\end{proof}

\paragraph{Odd depth.}
Let $s$ be the level in the second case of Proposition~\ref{prop:return-parity}.
Write $n_s+1=2^\tau\chi$ with $\chi$ odd and $\tau\ge1$.
The identity $2^{a_s}n_s=3^sN+H_s$ determines both parameters at level $s$.

\begin{proposition}\label{prop:return-birth}
The next row of positive weight is born at level $s+\tau$.
The mediant at that step is $3^\tau\chi-1$, its 2-part is
$d=2^{\dd(3^\tau\chi-1)}$, and the new weight is $B_s(d-1)$.
The first subsequent return occurs at this birth if and only if
\begin{equation}\label{eq:return-birth-test}
                 (d+1)(2/3)^\tau\ \ge\ 1+\theta_s .
\end{equation}
\end{proposition}
\begin{proof}
The first $\tau-1$ steps have $m=1$. Indeed, induction gives
$n_{s+j}+1=2^{\tau-j}3^j\chi$ for $0\le j<\tau$.
The new weights are zero, the old rows keep contributing to the shells,
and each such step increases $\theta$ when $\theta>1$.
Immediately before the birth, $n_{s+\tau-1}=2\cdot3^{\tau-1}\chi-1$,
which gives the stated mediant. It is even, so $d\ge2$.
Summing the $\tau$ shells in geometric progression with ratio $\gamma=2/3$ gives
\[
 C_{s+\tau}=C_s+\lambda_s(1-\gamma^\tau),\qquad
 \lambda_{s+\tau}=d\gamma^\tau\lambda_s .
\]
Comparing these expressions gives~\eqref{eq:return-birth-test}.
Every earlier row is accounted for since $B_s=\sum_{j=0}^sW_j$.
\end{proof}

If $\theta>1$ after this birth, the same formulas apply to the next
group of steps. Set $s_0=s$ and $s_{h+1}=s_h+\tau_h$, where
$\tau_h=\dd(n_{s_h}+1)$. Let $d_h$ here denote the 2-part of the
mediant on the last step of group $h$. The exact test after $k$ births is
\begin{equation}\label{eq:return-sum}
 \sum_{h=0}^{k-1}\lambda_{s_h}
       \big[(d_h+1)\gamma^{\tau_h}-2\big]\ \ge\ C_s-\lambda_s .
\end{equation}
Each summand equals $T_{s_{h+1}}-T_{s_h}$. The least such $k$ gives the
first return because $d_i=1$ on the intermediate steps of a group,
where $T_i$ strictly decreases by~\eqref{eq:motion}.

For $15$, the departure at level $2$ is followed by a return at level $4$,
when a row of weight $15$ is born. For $27$, after the departure at
level $3$, the first subsequent birth at level $7$ leaves $\theta_7>1$.
The return occurs only at level $40$. The next step, with divisor $16$,
gives $1$. A bound on the number of returns does not bound the waiting time.

\section{Extremal valuation words}\label{sec:extreme}
We first allow arbitrary finite words of positive exponents, retaining
$\theta_0=0$, $\lambda_0=1$, all weights, and recurrence~\eqref{eq:return-ratio}.
The word alone determines $C_i$, $\lambda_i$, and $\mathcal M_i$.
In particular, the same parity argument rules out $\theta_i=1$.
For a word $v$, let $r(v)$ count all crossings from $\theta>1$ to
$\theta<1$, including a crossing at the last step. For an integer anchor
we apply the bound to prefixes ending strictly before closure.

\begin{theorem}[Sharp growth factor per return]\label{th:extreme}
Let
\[
  \rho_*=\left(\frac{2^{19}}{3^{10}}\right)^{1/4}
        =1.726192966\ldots .
\]
If a word $v$ of length $t$ has $r(v)>0$ returns, then
\begin{equation}\label{eq:best}
 \mathcal M_t>\rho_*^{\,r(v)} .
\end{equation}
The base is optimal even up to a constant factor. For no $\rho>\rho_*$
does there exist $K>0$ such that $\mathcal M_t\ge K\rho^{r(v)}$
for all such prefixes of positive odd anchors before closure.
For every odd $N\ge3$,
\begin{equation}\label{eq:bestN}
 \boxed{\quad R(N)<\log_{\rho_*}(N/2).\quad}
\end{equation}
The sharpness assertion concerns~\eqref{eq:best}. We consider the
dependence of~\eqref{eq:bestN} on the size of the anchor separately.
\end{theorem}

\subsection{Which return segments must be treated together?}
Split the word immediately after each return. The first segment begins
at level zero and each subsequent segment starts where the preceding one
ends. We may discard the suffix after the last return since $\mathcal M$
is nondecreasing. Each remaining segment contains exactly one return,
at its end. Write $x$ and $y$ for its initial and final values of $\theta$,
and $G$ for the ratio of the final to the initial value of $\mathcal M$.
Both $x$ and $y$ belong to $[0,1)$.

Set $U=(1,3)$ and $V=(1,1,1,4)$. Write $1^a$ for a run of $a$ ones.
Whenever a segment $(1,1,3)$ or $(1,1,1,1,4)$ occurs after the first
segment, combine it with its immediate predecessor to form a double block.

\begin{lemma}[Classification by the final exponent]\label{lem:blocks}
These pairings are disjoint. Every double block has $G>96/25$.
Every remaining single block has $G>32/17$ except for $U$ and for
occurrences of $V$ after the first return. The first block differs
from $U$ and satisfies one of the two strict bounds.
\end{lemma}
\begin{proof}
Let $m$ be the final exponent of a segment and $z$ the value of
$\theta$ just before that step. A return requires $1<z<(2^m-1)/3$,
so $m\ge3$. For one step with exponent $b$ and output $y'$,
equation~\eqref{eq:mass-gain} gives the factor
\begin{equation}\label{eq:localratio}
 \frac{\mathcal M_{\rm out}}{\mathcal M_{\rm in}}
 =\left(1-\frac{1-2^{1-b}}{1+y'}\right)^{-1}.
\end{equation}
For $m=3$, $m=4$, and $m\ge5$, the last step contributes a factor
strictly greater than $8/5$, $16/9$, and $32/17$, respectively.

Suppose $m=3$ or $4$ and the segment has another birth.
Choose the last birth before the return step. Its output $y'$ is at most
$z$, since only ones can intervene and $(3\theta+1)/2>\theta$ for
$\theta\ge0$. This birth has $b\ge2$ in~\eqref{eq:localratio}.
For $m=3$, $y'<7/3$ gives a factor greater than $20/17$.
For $m=4$, $y'<5$ gives a factor greater than $12/11$.
Multiplication by the last-step factor yields $G>32/17$ or
$G>64/33>32/17$, respectively.

It remains to consider segments $(1^a,m)$ with $a\ge1$.
Just before the final step, $z=(3/2)^a(1+x)-1$.
For $m=3$ and $a\ge3$ we have $z\ge19/8>7/3$.
For $a=1$ the segment is $U$, which cannot be first since an initial
exponent $1$ gives $\theta_1=1/2$. For $a=2$ we need $x<13/27$.
At $x=0$ the factor is $17/9>32/17$.

For $m=4$, direct substitution gives
\[
 y=\frac{3^{a+1}(1+x)-2^{a+1}}{2^{a+4}},\qquad
 G=1+\frac{7\cdot2^{a+1}}{3^{a+1}(1+x)} .
\]
For $a=1,2$ this gives $G>23/9$ and $G>55/27$, respectively.
For $a=3$ we have $V$, which requires $x<7/9$ and gives
$G=193/81>32/17$ at $x=0$. For $a=4$ we need $x<5/27$ and obtain
$G=467/243>32/17$ at $x=0$. For $a\ge5$, $z\ge211/32>5$.

Thus each of the two segments to be paired starts at $x<1/2$ if it
is not first. Its predecessor ends at this same value. The last
exponent of the predecessor is at least $4$, because a return with
$m=3$ gives $y>1/2$. By~\eqref{eq:localratio} the predecessor
contributes a factor greater than $(1-7/12)^{-1}=12/5$.
The combined factor exceeds $(12/5)(8/5)=96/25$.
Both $U$ and $(1,1,3)$ end above $1/2$, as do $V$ and $(1,1,1,1,4)$,
for which $y\ge65/128$. None of these segments can be the left half
of a double block. Hence the double blocks are disjoint.
\end{proof}

\subsection{A bound for a group of blocks}
To each block other than $U$ append the entire run $U^k$ that follows it,
allowing $k=0$. Lemma~\ref{lem:blocks} ensures that the resulting groups
account for every return. A group is of type B if it starts with the
single block $V$ and this $V$ was not the first segment of the word.
All other groups, including the first, are of type A.

At group boundaries define
\begin{equation}\label{eq:pot17}
 c=\frac{11}{15},\quad b=\frac79,\qquad
 f(x)=\begin{cases}1+c,&c<x<b,\\1+x,&0\le x\le c\ \text{or}\ b\le x<1,\end{cases}
 \quad \mathcal F_i=\lambda_i f(\theta_i).
\end{equation}
Holding $f$ constant at $1+c$ on $(c,b)$ allows us to estimate several
successive returns together. The function jumps upward at $b$.
For all $x\in[0,1)$,
\[
 \frac{39}{40}=\frac{1+c}{1+b}<\frac{f(x)}{1+x}\le1,
 \qquad \mathcal F_0=1 .
\]
Thus $\mathcal F_i\le\mathcal M_i$. The function $f$ only affects
the comparison at group boundaries. It leaves all weights and divisors unchanged.

\begin{lemma}\label{lem:potential}
For a group with $h$ returns,
$\mathcal F_{\rm out}/\mathcal F_{\rm in}\ge\rho_*^h$.
The inequality is strict for every group of type A.
\end{lemma}
\begin{proof}
\emph{Type A.} Set $u=16/9$. The pair $U$ multiplies $\lambda$ by $u$
and maps $\theta$ to $(9\theta+5)/16$. If the run $U^k$ starts at
$\theta=x$, its growth factor for $\mathcal M$ is
\[
 \frac{u^k(1+5/7)+x-5/7}{1+x}\ \ge\ \frac{6u^k+1}{7}.
\]
The fraction is nonincreasing in $x$ and the right-hand side is its
value at $x=1$. For a group starting with a single block the growth
factor for $\mathcal F$ is therefore strictly greater than
\[
 A_k=\frac{39}{40}\cdot\frac{32}{17}\cdot\frac{6u^k+1}{7}.
\]
We have $A_0=156/85$, $A_1=52/17$, and $A_2=4004/765$.
Taking fourth powers gives $A_k^4>(2^{19}/3^{10})^{k+1}$ for $k=0,1,2$.
The ratios $A_{k+1}/A_k=u-(u-1)/(6u^k+1)$ increase with $k$, and
$A_3/A_2=1205/693>\rho_*$. Induction now gives $A_k>\rho_*^{k+1}$.
For a double block the bound gains a factor of
$(96/25)/(32/17)=51/25>\rho_*$, accounting for the second return.

\emph{Type B.} The group $VU^k$ begins at $0<x<b$.
Its final value of $\theta$ and its scale factor are, respectively,
\begin{equation}\label{eq:groupB}
 F_k(x)=\frac57+\left(\frac{81x+65}{128}-\frac57\right)u^{-k},
 \qquad D_k^*=\frac{128}{81}u^k .
\end{equation}
Indeed, the three ones in $V$ are followed by the exponent $4$ that
completes the return. The factor for $\mathcal F$ is therefore
$D_k^* f(F_k(x))/f(x)$.

\emph{Case $k=3$.} Here $D_3^*=\rho_*^4$.
The fixed point of $F_3$ is $x_*=355\,225/465\,239>c$.
The slope of $F_3$ lies strictly between zero and one, and
\[
 c<F_3(c)=\frac{996\,319}{1\,310\,720}
 <F_3(b)=\frac{1567}{2048}<b .
\]
For $0\le x\le c$ we have $x<F_3(x)\le F_3(c)<b$.
As $f$ is nondecreasing on $[0,b)$, we obtain $f(F_3(x))\ge f(x)$.
For $c<x<b$ both $x$ and $F_3(x)$ belong to $(c,b)$, where $f$
is constant. This gives equality.

\emph{Cases $k=0,1,2$.} Equation~\eqref{eq:groupB} gives
$0<F_k(0)<c<b<F_k(c)$ and $F_k(b)\le1$, with $F_0(b)=1$.
The slope $\alpha_k=(81/128)u^{-k}$ lies in $(0,1)$, so
$0<F_k(x)<1$ for $0<x<b$. Wherever $f$ acts on both arguments
by $t\mapsto1+t$, the ratio
\[
 \frac{1+F_k(x)}{1+x}
 =\alpha_k+\frac{1+F_k(0)-\alpha_k}{1+x}
\]
is strictly decreasing, since $1+F_k(0)>\alpha_k$.

Let $F_k(z_k)=b$. Then $0<z_k<c$.
On $[0,z_k)$ the ratio $f(F_k(x))/f(x)$ decreases strictly.
The formula above proves this until $F_k(x)$ reaches $c$.
Thereafter the numerator is constant and $1+x$ increases.
At $z_k$ the ratio jumps upward. It decreases again on $[z_k,c]$
and increases on $[c,b)$ with constant denominator. We therefore
compare the left limit at $z_k$ and the value at $c$.
After multiplication by $D_k^*$ the two quantities are as follows.
\begin{center}
\begin{tabular}{@{}crrr@{}}
\toprule
$k$ & $z_k$ & $D_k^*(1+c)/(1+z_k)$ & $D_k^*(1+F_k(c))/(1+c)$\\\midrule
$0$ & $311/729$ & $48/25$ & $631/351$\\
$1$ & $3311/6561$ & $9984/3085$ & $3173/1053$\\
$2$ & $37\,991/59\,049$ & $159\,744/30\,325$ & $49\,037/9477$\\\bottomrule
\end{tabular}
\end{center}
In each row the last entry is smaller than the preceding entry.
Its fourth power is strictly greater than $(2^{19}/3^{10})^{k+1}$.

\emph{Case $k\ge4$.} The intervals $F_k([0,b])$ are nested and
shrink to $5/7$, since $F_0(0)<5/7<F_0(b)$. Thus
\[
 \frac{5\,818\,465}{8\,388\,608}=F_4(0)
 \le F_k(x)\le F_4(b)=\frac{24\,343}{32\,768}<b .
\]
Using $F_4(0)<c$ gives
\[
 D_k^*\frac{f(F_k(x))}{f(x)}
 \ge D_4^*\frac{1+F_4(0)}{1+c}\,u^{k-4}
 >\rho_*^5 u^{k-4}\ge\rho_*^{k+1}.
\]
For the strict inequality, raise the rational coefficient of $u^{k-4}$
to the fourth power and compare it with $(2^{19}/3^{10})^5$.
The last inequality uses $u>\rho_*$.
\end{proof}

\begin{proof}[Proof of the bounds in Theorem~\ref{th:extreme}]
Apply Lemma~\ref{lem:potential} to all groups through the last return,
at level $i_r$. Since the first group is of type A, we obtain
$\rho_*^{r(v)}<\mathcal F_{i_r}\le\mathcal M_{i_r}\le\mathcal M_t$.
This proves~\eqref{eq:best}. For an integer anchor the number of visits
is finite by Theorem~\ref{th:return-count}. If $R(N)>0$, apply the
bound to the prefix ending at the last nonterminal return and
use~\eqref{eq:half}. If $R(N)=0$, it suffices that $N/2>1$.
\end{proof}

\subsection{Attaining the limiting factor on integer anchors}
\begin{lemma}[Repeating a prescribed word]\label{lem:repeat}
Let $w$ be a nonempty word of length $L$ with exponent sum $a$.
Compute $H_w$ from~\eqref{eq:historysum} starting at $H_0=0$.
Put $q=2^a-3^L$. For any $j\ge1$ a positive odd integer $N$
realizes $w^j$ if and only if
\begin{equation}\label{eq:repeatedword}
 qN\equiv H_w\pmod{2^{ja+1}} .
\end{equation}
For this lemma we allow the iteration to continue by $1\mapsto1$ after closure.
\end{lemma}
\begin{proof}
For any word $v$ of length $t$ with exponent sum $A$, the necessary
and sufficient condition for all divisions to be exact is
\[
 3^tN+H_v\equiv2^A\pmod{2^{A+1}} .
\]
Necessity follows from the oddness of $n_t$. For sufficiency, form
$Z_i=3^iN+H_i$ using the prescribed word. The congruence gives
$\nu_2(Z_t)=A$. If $\nu_2(Z_i)=a_i>a_{i-1}$, the identity
$3Z_{i-1}=Z_i-2^{a_{i-1}}$ implies $\nu_2(Z_{i-1})=a_{i-1}$.
Backward induction verifies every actual divisor and hence every weight.

For $v=w^j$, iterating the affine map gives
$qH_{w^j}=(2^{ja}-3^{jL})H_w$. Thus
\[
 q(3^{jL}N+H_{w^j})=3^{jL}(qN-H_w)+2^{ja}H_w .
\]
Since $q$, $3^{jL}$, and $H_w$ are odd, the preceding congruence
is equivalent to~\eqref{eq:repeatedword}.
\end{proof}

\begin{proof}[Proof of sharpness in Theorem~\ref{th:extreme}]
Take
\[
 \omega=VU^3=(1,1,1,4,1,3,1,3,1,3).
\]
The exponents sum to $19$. From~\eqref{eq:groupB} and $\theta_0=0$
we obtain
\[
 F_3(x)=\frac{3^{10}x+355\,225}{2^{19}},\qquad
 \theta_{10j}=x_*(1-\rho_*^{-4j}),\qquad
 \lambda_{10j}=\rho_*^{4j}.
\]
Each copy of the word starts in $[0,x_*]$, where $x_*<7/9$.
After two ones $\theta\ge5/4$, and after three it is larger still.
The exponent $4$ returns it to $(1/2,1)$ since
$1/2<65/128\le F_0(x)<1$. Each of the next three pairs $U$
takes $(1/2,1)$ first into $\theta>1$ and then back into $(1/2,1)$.
Thus, starting from $0$, we get exactly four returns per copy.

By Lemma~\ref{lem:repeat}, every finite power $\omega^j$ is realized
by the positive odd integers in the class
\begin{equation}\label{eq:extremalclass}
 465\,239\,N\equiv355\,225\pmod{2^{19j+1}} .
\end{equation}
The numerator $H_\omega=355\,225$ equals $2^{19}F_3(0)$.
For $j=1,2,3$ the least positive representatives are
$351\,375$, $309\,938\,445\,455$, and $247\,875\,310\,815\,894\,671$.
All $4j$ returns are nonterminal. The last exponent $3$ cannot
lead to $1$, and an earlier closure would force every remaining exponent
to equal $2$. We conclude that
\begin{equation}\label{eq:msharp}
 1<\frac{\mathcal M_{10j}}{\rho_*^{4j}}
    =1+x_*(1-\rho_*^{-4j})<2,\qquad
 \lim_{j\to\infty}\mathcal M_{10j}^{1/(4j)}=\rho_* .
\end{equation}
For $\rho>\rho_*$ the ratio $\mathcal M_{10j}/\rho^{4j}$ tends to zero.
This rules out a uniform positive factor $K$.
\end{proof}

\paragraph{One copy of the extremal word on an integer orbit.}
The table gives the first ten steps for $N=351\,375$. The last two
columns are $3^iC_i$ and $3^i\lambda_i$. An asterisk marks each level
where the former falls back below the latter. The index $i$ is the
output level, so the mediant and the divisor refer to the step from $i-1$.
\begin{center}\small
\begin{tabular}{@{}rrrrrrr@{}}
\toprule
$i$&$\mu_{i-1}$&$g_{i-1}$&$W_i$&$n_i$&$H_i$&$2^{a_i}$\\\midrule
$0$&---&---&1&$351\,375$&0&1\\
$1$&$527\,063$&2&0&$527\,063$&1&2\\
$2$&$790\,595$&2&0&$790\,595$&5&4\\
$3$&$1\,185\,893$&2&0&$1\,185\,893$&19&8\\
$4^*$&$1\,778\,840$&16&7&$222\,355$&65&128\\
$5$&$333\,533$&2&0&$333\,533$&323&256\\
$6^*$&$500\,300$&8&24&$125\,075$&1225&2048\\
$7$&$187\,613$&2&0&$187\,613$&5723&4096\\
$8^*$&$281\,420$&8&96&$70\,355$&$21\,265$&$32\,768$\\
$9$&$105\,533$&2&0&$105\,533$&$96\,563$&$65\,536$\\
$10^*$&$158\,300$&8&384&$39\,575$&$355\,225$&$524\,288$\\\bottomrule
\end{tabular}
\end{center}
The positive weights give $B_{10}=1+7+24+96+384=512$.
Taking their levels into account yields
\[
  \mathcal M_{10}=1+7\gamma^4+24\gamma^6+96\gamma^8+384\gamma^{10}
                =\frac{355\,225+524\,288}{3^{10}} .
\]
The cores exceed $1$ at every return. The occurrence of the finite
prefix $\omega$ does not imply periodicity of the integer orbit.

\subsection{What can repetitions of a fixed word achieve?}
In~\eqref{eq:extremalclass} the anchor may vary with $j$.
For a finite word $v$ realized as a prefix of the orbit of $N$, let
$r_N(v)$ count the nonterminal returns on that prefix. We discard
the step into $1$ and all subsequent steps when counting.

\begin{proposition}[Bound for a fixed period]\label{prop:quarter}
For every fixed nonempty word $w$ there is a constant $K_w'$ such that
for every $j\ge1$ and every odd $N>1$ realizing $w^j$,
\begin{equation}\label{eq:quarter}
 r_N(w^j)\le\tfrac14\log_2N+K_w'.
\end{equation}
No smaller coefficient than $1/4$ works for all fixed words, even
when the additive constant may depend on the word.
\end{proposition}
\begin{proof}
Use $a,q,L$ as in Lemma~\ref{lem:repeat}. Each return has its own preceding
departure. A departure requires exponent $1$ and a return requires
exponent at least $3$ by~\eqref{eq:motion}. Thus $4r_N(w^j)\le ja$.
If $qN\ne H_w$, Lemma~\ref{lem:repeat} gives
\[
 2^{ja+1}\le |qN-H_w|\le (|q|+H_w)N .
\]
Together these inequalities prove~\eqref{eq:quarter}.
If $qN=H_w$, then $n_L=N$, and for a fixed word there is at most one
such positive integer anchor. Theorem~\ref{th:return-count} bounds its
number of visits by a finite constant, which we can absorb into $K_w'$.
This argument allows for the possibility of nontrivial integer cycles.

For $w=U$ the family~\eqref{eq:rep13} has $\log_2N^{(j)}=4j+O(1)$ and
at least $j-2$ returns on the prescribed prefix alone.
This proves sharpness of the coefficient.
\end{proof}
For an arbitrary word the size of its modulus does not give a comparable
lower bound on the least representative. The proof uses the fact that
$q$ and $H_w$ are fixed. Moreover, \eqref{eq:quarter} places no bound
on returns after the prescribed prefix.

\section{Counting anchors with an initial run of zero weights}\label{sec:ones}
We now count initial intervals with a prescribed pattern of weights.
Suppose at least one new row has weight zero and all new weights
before the closing step are zero. For instance, the orbit
$151\to227\to341\to1$ has exponents $1,1,10$ and weights $1,0,0,511$.

\begin{theorem}[Counting function and limiting constants]\label{th:count-sharp}
Let $A(X)$ count the odd anchors $1<N\le X$ whose valuation word up to
and including first closure is $(\underbrace{1,\ldots,1}_{s},2k)$
with $s\ge1$ and $k\ge2$. Then, as $X\to\infty$,
\begin{equation}\label{eq:count-est}
 A(X)=\tfrac14\log_2 X+O(\log\log X).
\end{equation}
The error $\Delta(X)=A(X)-\tfrac14\log_2 X$ satisfies
\begin{equation}\label{eq:count-limits}
 \boxed{\quad
 \limsup_{X\to\infty}\frac{\Delta(X)}{\log_3\log_2 X}=\frac12,\qquad
 \liminf_{X\to\infty}\frac{\Delta(X)}{\log_3\log_2 X}=-\frac12 .
 \quad}
\end{equation}
\end{theorem}

\subsection{Recovering the anchor}
Let $w=(m_0,\ldots,m_{s-1})$, $s\ge1$, be an ordered list of positive
exponents. From $w$ compute $a_j,H_j,B_j,W_j$ successively for
$0\le j\le s$. Write $H_w=H_s$ to indicate the dependence on the word.

The order of operations at the last step matters. The word $w$ already
determines the shell $\lambda_s/3$ and hence the next left endpoint
$C_{s+1}=(3H_w+2^{a_s})/3^{s+1}$. The final divisor is still to be
determined. Prescribe this divisor as $4^k$ for an integer $k\ge1$.
At closure the right endpoint must then be
$R_{s+1,k}=2^{a_s+2k}/3^{s+1}=2^{2k-1}S_s$.

The difference of these two coordinates is the only possible interval
length. Denote it by $N^*_{s,k}$. When this length is a positive odd
integer realizing all prescribed divisions, we also write $N_w(k)$ to
emphasize its dependence on $w$. In the next congruence, $2^{-a_s}$
denotes the inverse of $2^{a_s}$ modulo $3^{s+1}$, which exists since
$2^{a_s}$ is coprime to $3$.

\begin{lemma}[Reconstruction of the initial interval]\label{th:inverse}
A positive odd anchor realizing $w$ and first reaching core $1$ at the
node $R_{s+1,k}$ exists if and only if $k\ge2$ and
\begin{equation}\label{eq:inverseclass}
 4^k\equiv 1+3\,2^{-a_s}H_w\pmod{3^{s+1}} .
\end{equation}
This congruence specifies one class $k\equiv K_w\pmod{3^s}$,
nonzero modulo $3$. For each such $k\ge2$ the anchor is unique and equals
\begin{equation}\label{eq:inverseanchor}
 N_w(k)=N^*_{s,k}=R_{s+1,k}-C_{s+1}
       =\frac{2^{a_s}(4^k-1)-3H_w}{3^{s+1}} .
\end{equation}
All these anchors share the weights $W_0,\ldots,W_s$.
The final weight is $W_{s+1}=B_s(2^{2k-1}-1)$, and the actual
divisors are $(2^{m_0},\ldots,2^{m_{s-1}},4^k)$.
The anchors increase strictly with the admissible index $k$.
\end{lemma}
\begin{proof}
Subtracting the prescribed endpoints gives~\eqref{eq:inverseanchor},
and integrality of this difference is equivalent to~\eqref{eq:inverseclass}.
The powers of $4$ generate all $3^s$ classes of the form $1+3v$ modulo
$3^{s+1}$. Indeed, expanding $(1+3^r u)^3$ for $r\ge1$ and $3\nmid u$
shows by induction that $\nu_3(4^{3^j}-1)=j+1$, so $4$ has order $3^s$.
Since $s\ge1$, we have $H_w\equiv2^{a_{s-1}}\pmod3$.
The right-hand side of~\eqref{eq:inverseclass} therefore differs from
$1$ modulo $9$, ruling out $3\mid k$.

We must still verify that integrality of the full length forces every
intermediate divisor. Start from $n_s=y_k\ge5$ and put $Q_j=2^{a_j}n_j-H_j$.
The congruence gives $3^s\mid Q_s$. If $3^j\mid Q_j$ for $j>0$, then
$H_j\equiv2^{a_{j-1}}\pmod3$ yields $2^{m_{j-1}}n_j\equiv1\pmod3$.
Hence $n_{j-1}=(2^{m_{j-1}}n_j-1)/3$ is an odd integer greater than $1$,
since the numerator is at least $5$ for odd $n_j>1$.
Substitution gives $Q_j=3Q_{j-1}$. Backward induction recovers all
cores down to $n_0=N_w(k)$. The identity $3n_{j-1}+1=2^{m_{j-1}}n_j$
with $n_j$ odd certifies the exact power of two at every step.
Finally $3y_k+1=4^k$. The weight formula follows from~\eqref{eq:switch},
and strict increase in $k$ is immediate from~\eqref{eq:inverseanchor}.
\end{proof}
Let $K_w$ be the least positive representative in~\eqref{eq:inverseclass},
$1\le K_w\le3^s$. If $K_w\ge2$, it is also the first admissible index.
If $K_w=1$, substituting $k=1$ gives $n_s=1$. Under the continuation
$1\mapsto1$, the first visit to $1$ then occurs by level $s$.
For first closure at $s+1$ take the next index $1+3^s$.
For instance, $(1,4)$ with $k=1$ recovers $3\to5\to1$, already closed
on step two. The complete word $(1,1,2,3,4)$ for $7$ also has $K_w=1$.
The first index yielding a new anchor with that prefix and first
closure on level six is $1+3^5=244$.

\paragraph{Relation to the predecessor tree.}
Wirsching~\cite{Wirsching} studied the combinatorial structure of
predecessor sets. Representations of odd integers connected to $1$
were studied by Goodwin~\cite[Theorem~2]{Goodwin} and by Daudin and
Pierre~\cite[Theorems~2--5]{DaudinPierre}. To compare the latter
description with~\eqref{eq:inverseclass}, read the exponents in reverse
order. In their notation the length is $b=s+1$, the chronologically
last exponent is $v_1=2k$, and $(v_2,\ldots,v_b)=(m_{s-1},\ldots,m_0)$.
The modulus $2\cdot3^{b-1}$ for $v_1$ gives the modulus $3^s$ for $k$.
This recovers the known parametrization. Here we also identify the
parts of the table shared by the entire class, verify every intermediate
divisor, and explicitly exclude continuations past the first visit to $1$.
The number $151$ also appears in the table on p.~7 of~\cite{DaudinPierre}.

\subsection{Parametrizing the family}
The orbit of $151$ uses the divisor $2$ twice before closure.
Consider any word $w=(1,\ldots,1)$ of length $s\ge1$.
Then $a_s=s$ and $W_1=\dots=W_s=0$. The only nonzero row before
the last step has weight $W_0=1$, so~\eqref{eq:physical} gives
\[
 C_s=1-(2/3)^s,\qquad H_w=3^s C_s=3^s-2^s .
\]
Substituting in~\eqref{eq:inverseanchor} of Lemma~\ref{th:inverse}
for $k\ge2$ gives
\[
 N_w(k)=\frac{2^s(4^k-1)-3(3^s-2^s)}{3^{s+1}}
       =\left(\frac23\right)^{s+1}(2^{2k-1}+1)-1 .
\]
As $2^{s+1}$ is invertible modulo $3^{s+1}$, condition~\eqref{eq:inverseclass}
is equivalent to $2^{2k-1}+1\equiv0\pmod{3^{s+1}}$.
For odd $p=2k-1$ we have $\nu_3(2^p+1)=1+\nu_3(p)$.
Indeed, if $x\equiv-1\pmod3$, then $x^2-x+1\equiv3\pmod9$.
Replacing $x$ by $x^3$ therefore raises $\nu_3(x+1)$ by one.
For any odd $d$ coprime to $3$, the quotient $(x^d+1)/(x+1)$ is
congruent to $d$ modulo $3$, so raising $x$ to this power preserves the valuation.

Consequently $3^s\mid p$. Conversely, each positive odd multiple of
$3^s$ gives $k=(p+1)/2\ge2$, and Lemma~\ref{th:inverse} guarantees
all preceding divisions and first closure. The full family is
\[
 N+1=(2/3)^{s+1}(2^p+1),\qquad p=(2r+1)3^s,\qquad r=0,1,2,\ldots .
\]
For fixed $s$ the minimum $N_s$ occurs at $p=3^s$
(\href{https://oeis.org/A287319}{OEIS A287319}, index $s+1$).

Daudin and Pierre give the full family in~\cite[\S\,3.4, pp.~8--9]{DaudinPierre}.
Their Theorem~5 singles out the least representative.
The alternative proof on p.~9 allows any odd multiple of $3^s$.
In the last formula on that page their $b$ equals our $s$ and their
$p$ corresponds to our $r$. The parametrization with $s\ge0$ also
appears in \href{https://oeis.org/A402391}{OEIS A402391}.
Theorem~\ref{th:count-sharp} concerns the number of these anchors up to
a given bound and the fluctuations of the counting error.

The pair $(s,p)$ is unique. From $N+1$ we recover $s=\nu_2(N+1)-1$,
and then $2^p=(3/2)^{s+1}(N+1)-1$ determines $p$.
For example, $151$ gives $s=2$ and $p=9$.

\subsection{Upper and lower limits of the normalized error}
\begin{proof}[Proof of Theorem~\ref{th:count-sharp}]
\emph{Count for a fixed run length.}
For $X\ge3$ write
\[
 u=\log_2(X+1),\qquad c=\log_2(3/2),\qquad
 b_s=\log_2\big((3/2)^{s+1}-2^{-u}\big).
\]
By the formula for $N+1$, the condition $N\le X$ is equivalent to
$p\le u+b_s$. For $s\ge1$ we have the strict inequalities
\[
 0<b_s<c(s+1)<3^s/2.
\]
Indeed, $(3/2)^2-1/4>1$, and the last bound holds for $s=1$ since
$(3/2)^4<2^3$. When $s$ increases by one, the left side of the last bound grows
by a factor of less than two and the right side triples. Since $p\ge3^s$, we get
$p<u+p/2$, hence $p<2u$. It suffices to consider
$s\le J=\lfloor\log_3(2u)\rfloor$.
Counting the positive odd multiples of $3^s$ up to $u+b_s$ and using
uniqueness of the parameters yields
\begin{equation}\label{eq:count-exact}
 A(X)=\sum_{s=1}^{J} A_s(X),\qquad
 A_s(X)=\left\lfloor\frac{u+b_s}{2\cdot3^s}+\frac12\right\rfloor .
\end{equation}

\emph{Uniform estimate.}
Rounding each summand incurs an error of at most $1/2$ in absolute
value. The total correction from $b_s$ is bounded by the convergent
series $c\sum_{s\ge1}(s+1)/(2\cdot3^s)$. The main sum and omitted tail are
\[
 \sum_{s\ge1}\frac{u}{2\cdot3^s}=\frac u4,\qquad
 \sum_{s>J}\frac{u}{2\cdot3^s}=\frac{u}{4\cdot3^J}<\frac38 .
\]
Since $u-\log_2 X=O(1/X)$, we obtain
\[
 |\Delta(X)|\le \frac J2+O(1)=\tfrac12\log_3 u+O(1).
\]
This proves~\eqref{eq:count-est} and bounds both limits
in~\eqref{eq:count-limits}. We now show that the rounding errors
can accumulate with either sign at the indicated rate.

\emph{Upper limit.}
Take $X_j^+=2^{3^j}-1$ for $j\ge1$. Then $u=3^j$ and $J=j$.
For every $1\le s\le j$, the number $3^j$ is an odd multiple of $3^s$.
The next such multiple exceeds it by $2\cdot3^s$, whereas $0<b_s<3^s/2$.
Thus $3^j$ is the last admissible multiple simultaneously for all these
values of $s$. We obtain
\[
 A(X_j^+)=\sum_{s=1}^j\frac{3^{j-s}+1}{2}
         =\frac{3^j-1}{4}+\frac j2,\qquad
 \Delta(X_j^+)=\frac j2+O(1).
\]

\emph{Lower limit.}
Put $X_j^-=2^{3^j-j}-1$ for $j\ge2$. Now $u=3^j-j$ and again $J=j$,
since $3^j\le2(3^j-j)<3^{j+1}$. We have $b_s<c(j+1)<j$ for $1\le s\le j$,
using $c<2/3$, which follows from $(3/2)^3<4$.
Set $m=\lceil\log_3 j\rceil$. For $m\le s\le j$, $3^s\ge j$ and hence
\[
 3^j-3^s < u+b_s < 3^j .
\]
For each such $s$, the multiple $3^j$ is excluded, while all smaller
positive odd multiples of $3^s$ remain. Thus
$A_s(X_j^-)=(3^{j-s}-1)/2$, including the value zero for $s=j$.
Subtracting the main terms gives
\[
 \sum_{s=m}^j\left(A_s(X_j^-)-\frac{u}{2\cdot3^s}\right)
   =-\frac{j-m+1}{2}+\frac j2\sum_{s=m}^j3^{-s}
   =-\frac j2+O(\log j).
\]
The sum multiplied by $j/2$ is at most $3j/(4\cdot3^m)\le3/4$.
The first $m-1$ terms contribute $O(\log j)$ to the error by the
uniform estimate for each summand. Thus $\Delta(X_j^-)=-j/2+O(\log j)$.
Along both sequences $\log_3\log_2 X_j^\pm=j+o(1)$.
Together with the uniform estimate this proves both limits in~\eqref{eq:count-limits}.
\end{proof}

The simultaneous change in two summands is visible already at $j=2$.
At $X_2^-=127$ only the anchor $3$ is counted. At $X_2^+=511$ the
exponent $p=9$ is admissible for both $s=1$ and $s=2$, adding $227$
and $151$, respectively. The counts at these thresholds are $1$ and $3$.

Allowing $s=0$ adds the anchors $y_k=(4^k-1)/3$.
There are $\lfloor\log_4(3X+1)\rfloor$ such values in $[1,X]$,
including $y_1=1$, already closed at level zero. The leading coefficient
of $\log_2 X$ becomes $3/4$. The additional error is bounded, so both
limiting constants remain unchanged after subtracting the new main term.
Up to $10^6$ the list for $s\ge1$ is $3$, $151$, $227$, $14\,563$, $932\,067$.
Including $s=0$ and counting $1$ once gives $15$ values in all.

\paragraph{Returns and the duration of a departure.}
For $s\ge2$ the first $s$ new weights vanish, so
$T_i=2(2/3)^i-1<0$ for $2\le i\le s$.
Every anchor in this subfamily has $R(N)=0$ and its first return is
closure itself. Since such an anchor exists for every $s\ge2$, a single
excursion can be arbitrarily long even with zero nonterminal returns.

\section{Scope and open questions}
\subsection{Binary reconstruction and comparison orbits}
The oddness of $n_i$ and~\eqref{eq:historysum} imply
\[
 N\equiv (2^{a_i}-H_i)3^{-i}\pmod{2^{a_i+1}} .
\]
If $2^{i+1}\ge N+1$, then $N<2^{a_i+1}$, so the least nonnegative
residue recovers the anchor itself using only the shells already added.
Determining the next exponent requires evaluating the mediant.

\paragraph{Relation to Bernstein's formula.}
In the binary parity code of the shortcut map (which halves even inputs
and maps odd $n$ to $(3n+1)/2$), the odd steps occupy positions $a_j$.
Continuing the code from level $i$ with positions $a_i+2h$ for $h\ge0$
gives $Q^{(i)}=\sum_{j<i}2^{a_j}-2^{a_i}/3$ in $\mathbb Z_2$.
In Bernstein's formula~\cite{Bernstein}, see also~\cite[(1.6)]{BL},
the finite part contributes $-C_i$ and the tail contributes
$-2^{a_i}3^{-i-1}\sum_{h\ge0}(4/3)^h=\lambda_i$ in $\mathbb Q_2$.

Thus $\Phi(Q^{(i)})=T_i$, where $\Phi$ maps a parity code to its 2-adic
starting value. The code has the actual prefix followed by an infinite
tail of exponents equal to two. For $n_i>1$ and $|2|_2=1/2$,
$|N-T_i|_2=2^{-a_i-\nu_2(n_i-1)}$. This norm can tend to zero
while the real gap stays positive.

The table gives periodic orbits for comparison. For $qn+c$ we divide
by $2^{\nu_2(qn+c)}$. For a fraction with odd denominator we take the
valuation of the numerator. Each word lists the exponents of the divisors.
\begin{center}\small
\begin{tabular}{@{}lllp{.36\linewidth}@{}}
\toprule
Rule & Start & Word & Change of setting\\\midrule
$5n+3$ & $43$ & $(1,2,4)$ & Another affine rule on integers\\
$3n+1$ & $19/5$ & $(1,1,3)$ & Positive nonintegral cores\\
$3n+1$ & $211/13$ & $(1,1,1,1,4)$ & Nonintegral cores all above five\\
$3n+1$ & $-5$ & $(1,2)$ & Negative integer cores\\
\bottomrule
\end{tabular}
\end{center}
For example, $43\to109\to137\to43$ under $5n+3$, and
$19/5\to31/5\to49/5\to19/5$ under $3n+1$.
For rational cycles see~\cite{LagR,HH}. Every core in the cycle through
$211/13$ exceeds five. Thus the affine identity together with $n_i\ge5$
still permits periodic orbits over the rationals. Work on integer cycles
also uses runs of ascending steps~\cite{Steiner,Brox,Simons,Hercher,HercherC}.
Our return count depends on the values of $\theta_i$ along prefixes.

\subsection{Two distinct extremal questions}
Equations~\eqref{eq:rep13} and~\eqref{eq:bestN} give
\begin{equation}\label{eq:limsup17}
 \frac14\le
 \limsup_{\substack{N\to\infty\\N\text{ odd}}}
 \frac{R(N)}{\log_2N}
 \le\frac{1}{\log_2\rho_*}=1.269690\ldots .
\end{equation}
In $\omega^j$ there are four returns per $19$ units of total valuation.
The least positive representative in~\eqref{eq:extremalclass} has binary
length $19j+O(1)$. Indeed, $0<355\,225/465\,239<1$, so
$465\,239N-355\,225$ is nonzero and has absolute value at least $2^{19j+1}$.
The modulus itself gives the upper bound. The prescribed prefix thus
contributes a ratio of $4/19+o(1)$ for this representative, even though
the same prefix gives the sharp base in~\eqref{eq:best}.

\paragraph{Open questions.}
Is there an $\varepsilon>0$ such that infinitely many odd $N$ satisfy
$R(N)>(1/4+\varepsilon)\log_2 N$? What is the limit superior
in~\eqref{eq:limsup17}? This question depends on how the positions of
the exponents affect the size of the residue representative.
For example, $N=7\,270\,199$ has $16$ nonterminal returns,
$\tau_1=58$, and $a_{58}=115$. A single orbit gives no asymptotic estimate.

Closure involves a different quantifier. By Theorem~\ref{th:return-count}
it is necessary and sufficient to rule out a final departure with no return.
At odd depth this requires the sum in~\eqref{eq:return-sum} to reach
the stated threshold at least once. The upper bound on the number of
returns does not establish the existence of the next return.

\paragraph{Computations and reproducibility.}
Over all odd $3\le N\le500\,001$, grouping the steps through the last
nonterminal return yielded $877\,032$ groups. Of these, $861\,275$
were of type A with a single initial block, $7879$ were of type A with
a double block, and $7878$ were of type B. Taking fourth powers allowed
exact integer checks of the strict inequality in Lemma~\ref{lem:potential}
for all $869\,154$ groups of type A and of the weak inequality for each
group of type B. The maximum $R(N)$ in this sample was $12$, first
attained at $N=184\,443$. For comparison, Ba\v{r}ina~\cite{Barina}
examines whether all starting values up to a given bound reach $1$.

The directory \texttt{anc} contains the verification code and instructions.
Run \texttt{python verify.py} there with Python 3.9 or later to trace
$7$ and $151$, check the rational constants in the proofs, and verify
the prefixes $\omega^j$ for $1\le j\le20$.
We checked~\eqref{eq:count-exact} by direct enumeration up to $100\,001$
and by counting multiples at the thresholds $X_j^\pm$ for $2\le j\le8$.
Run \texttt{python verify.py -{}-extended} to reproduce the full sample
of groups.

\paragraph{Use of computational and language tools.}
The author used OpenAI tools in developing and checking the mathematical
arguments; in writing, translating, and editing the manuscript; and in
preparing the verification code. The author used Google Gemini for the verification of mathematical calculations. The author takes responsibility for all statements and
conclusions.
\smallskip
{\footnotesize\noindent
\copyright\ 2026 E. Dyachenko.
\href{https://creativecommons.org/licenses/by/4.0/}{CC BY 4.0}.}

\end{document}